\documentclass[12pt]{amsart}
\usepackage{amssymb,amsmath}
\usepackage{geometry}    
\usepackage{mathrsfs}

\usepackage{graphicx}

\usepackage{vmargin}

\usepackage{tikz}  

\setmargrb{1in}{1in}{1in}{1in}

\newtheorem{theorem}{Theorem}[section]
\newtheorem{lemma}[theorem]{Lemma}

\newtheorem{corollary}[theorem]{Corollary}
\theoremstyle{definition}
\newtheorem{definition}{Definition}
\newtheorem{remark}{Remark}

\newtheorem{problem}{Problem}

\usepackage{yfonts}

\usepackage{xcolor}

\usepackage{bbm}

\begin{document}
	
	\title[Topology of uniform mixed Littlewood type problems]{Topology of uniform mixed Littlewood type problems}
	
	\author{Johannes Schleischitz}

	\thanks{ School of Computer, data and mathematical sciences (CDMS),
    Western Sydney University, Australia  \\
		J.schleischitz@westernsydney.edu.au}

\begin{abstract}
      We study uniform variants of two mixed Littlewood type problems introduced by Einsiedler, Kleinbock and Badziahin, Bugeaud, involving both a real and a $p$-adic number. We show that for some problems
      the exceptions form a residual set, while for other problems it is meager. Similar phenomena are observed for inhomogeneous and
      general $S$-arithmetic settings, however open questions remain here.
      As a byproduct some metrical information is obtained as well.
      Our results can also be seen complementary to recent results by the author on the uniform $p$-adic Littlewood problem.
\end{abstract}

\maketitle

{\footnotesize{

		Math Subject Classification 2020: 11J13, 11J20, 11J61}}

\section{ Some Littlewood type problems: Ordinary vs uniform}  \label{intro}

We start with 
two Littlewood type problems that have been investigated: 
Einsiedler and Kleinbock~\cite{ek} studied if
for any $(\alpha,\beta)\in \mathbb{R}\times \mathbb{Q}_p$ we have
\begin{equation} \label{eq:ONEAND}
\liminf_{q,r\in\mathbb{Z}, \; |q|\to\infty,|r|\to\infty} 
   |q|\cdot \vert q\alpha-r|\cdot |q\beta-r|_p=0.
\end{equation}
A formulation claimed equivalent in~\cite{debu} 
is that for any $(\alpha,\beta)\in \mathbb{R}\times \mathbb{Q}_p$ we have
\begin{equation} \label{eq:brado}  \tag{EK}
\inf_{q,r\in\mathbb{Z}\setminus \{0\}} 
   |q|\cdot \vert q\alpha-r|\cdot |q\beta-r|_p=0.
\end{equation}
Indeed, the non-trivial implication of the equivalence stems
from the fact that twisting pairs via $(q,r)\to (qp^k,rp^k)$ just
gives a factor $p^k$ in the left hand sides, so choosing $k=k_{q,r}(\alpha,\beta)\to\infty$ sufficiently slowly increasing along a sequence of suitable $(q,r)$
inducing \eqref{eq:brado}, we may assume $|q|, |r|\to\infty$. 
That being said, it appears not entirely clear whether the equivalence extends to the according inhomogeneous generalizations 
of \eqref{eq:ONEAND}, \eqref{eq:brado} studied in~\S~\ref{inho} below,
or if we additionally impose coprimality of $q,r$. This may be worth studying.

A stronger conjecture (at least formally), originating explicitly in~\cite{debu} 
imposes that for any $(\alpha,\beta)\in \mathbb{R}\times \mathbb{Q}_p$ we have
\begin{equation} \label{eq:jja} \tag{EK+}
\inf_{q,r\in\mathbb{Z}\setminus \{0\}} 
   \max\{|q|,|r|\}\cdot \; \vert q\alpha-r|\cdot |q\beta-r|_p=0.
   \end{equation}
   While the difference between \eqref{eq:brado}, \eqref{eq:jja} may appear subtle at first glance, they indeed deserve individual consideration.  
   The reason is essentially 
   that $|q|$ and $|r|$ need not 
   be of similar magnitude if $|q\beta-r|_p$ is small,
   as can be seen by considering $\beta=\sum p^{n!}\in \mathbb{Q}_p$ which provides small evaluation for any pair $(q,r)=(q_N,r_N):=(1, \sum_{n\le N} p^{n!})$.
   
It was shown in~\cite[Theorem~5.2]{ek} that counterexamples to \eqref{eq:brado}, or equivalently \eqref{eq:ONEAND}, form a set of Hausdorff dimension $0$, however it remains open
if the set of exceptions is non-empty. The zero Hausdorff
dimension claim was extended to exceptions to \eqref{eq:jja} in~\cite{bbek}.
Further it has been shown 
by Badziahin and Bugeaud~\cite{badbug}
that certain pairs of quadratic irrational numbers are counterexamples to \eqref{eq:jja}, see also~\cite{debu} and~\S~\ref{bb} below. To keep our exposition short, we refer to the above quoted papers~\cite{badbug, bbek, debu, ek} and also~\cite{goro} for more literature and background to these problems.

Inspired by work of Bandi, Fregoli and Kleinbock~\cite{bfk}
and the author~\cite{ichulc} on similar Littlewood type problems, we want to study natural uniform variants of \eqref{eq:brado}, \eqref{eq:jja}.
We first introduce the uniform analogue of \eqref{eq:brado}.

\begin{definition}
    We say a pair $(\alpha,\beta)\in \mathbb{R}\times \mathbb{Q}_p$ satisfies (U.EK) if
    \[
    \limsup_{Q\to\infty} Q \inf_{q,r\in\mathbb{Z}\setminus \{0\}, |q|\le Q } 
   \vert q\alpha-r|\cdot |q\beta-r|_p=0.
    \]
\end{definition}

The natural uniform analogue of \eqref{eq:jja} reads as follows.

\begin{definition}
    We say a pair $(\alpha,\beta)\in \mathbb{R}\times \mathbb{Q}_p$ satisfies (U.EK+) if
    \[
    \limsup_{Q\to\infty} Q \min_{q,r\in\mathbb{Z}\setminus \{0\}, \max\{|q|,|r|\}\le Q } 
   \vert q\alpha-r|\cdot |q\beta-r|_p=0.
    \]
\end{definition}

Clearly again (U.EK+) is stronger than (U.EK).
Since (U.EK+) is also stronger than (EK+), by the result from~\cite{badbug} recalled above, we know
that there are some algebraic counterexamples. 
However, it is unknown
if counterexamples to (EK+) form an uncountable set.
On the other hand,
it is a rather direct consequence of~\cite{ichulc} that 
the counterexamples to both (U.EK) and (U.EK+) are uncountable.

\begin{theorem}[Schleischitz]  \label{AA}
    For $\beta=0$ the identical fibered sets
\begin{equation} \label{eq:Set}
\{ \alpha\in \mathbb{R}: (\alpha,0) \; \text{exception to} \; (U.EK) \}=\{ \alpha\in \mathbb{R}: (\alpha,0) \; \text{exception to} \; (U.EK+) \}
\end{equation}
contain a dense $G_{\delta}$ subset of $\mathbb{R}$ of Hausdorff dimension at least $1/2$. 
\end{theorem}

Indeed,
the set \eqref{eq:Set} coincides with the set of reciprocals of the counterexamples to the uniform mixed Littlewood conjecture studied in~\cite[\S~3]{ichulc},
which has been shown residual and of Hausdorff dimension at least $1/2$ in~\cite[Theorem 3.1, (i)]{ichulc}. 
Clearly passing to reciprocals preserves the residuality and Hausdorff dimension.

Regarding metrical theory of (U.EK), (U.EK+),
in view of results in~\cite{chinesen} on the classical real
uniform Littlewood Conjecture (ULC), it should probably be expected that the set of
counterexamples to (U.EK), (U.EK+), as well as the fibered set 
in Theorem~\ref{AA}, are winning sets, thus of full Hausdorff
dimension.
On the other hand, the results from~\cite{bfk}
suggest that the counterexamples to (U.EK), possibly
also (U.EK+), are Lebesgue nullsets. However, none of these 
claims appears to be known. In this paper we want to take another avenue
and, similar to~\cite{ulcinh}, study (U.EK), (U.EK+) with respect to topology. The special fiber result Theorem~\ref{AA} does not provide us with much information about the topological structure of the counterexamples to (U.EK) and (U.EK+) in $\mathbb{R}\times \mathbb{Q}_p$.
Motivated by results from~\cite{ichulc},
it may appear natural to conjecture that
    the counterexamples to (U.EK) and (U.EK+) contain 
    a dense $G_{\delta}$ set. However, we will show
    that this only holds for exceptions to (U.EK+).
    In~\S~\ref{inho}
    we will also address inhomogeneous settings, similar
    to~\cite{ulcinh}. 
    We remark that while metrical theory 
    is not the focus of this paper, 
    some information and heuristics, potentially the 
    basis for further work on these topics, will be contained
    in our results below as well. Regarding metrical theory
    for other dimensions than Hausdorff, 
    we remark that any dense $G_{\delta}$ set has full packing dimension, see~\cite{ichulc}, so we point out here that our topological results will implicitly yield this for many of our sets studied below.  

\section{Topological results on $(U.EK), (U.EK+)$}


    For (U.EK+) the following takes place.

    \begin{theorem} \label{45}
    The counterexamples to (U.EK+) 
    form a dense $G_{\delta}$ set. More precisely, 
    the set
       \begin{equation}  \label{eq:Qq}
    \left\{ (\alpha,\beta)\in \mathbb{R}\times \mathbb{Q}_p:\; \limsup_{Q\to\infty} Q \min_{q,r\in\mathbb{Z}\setminus \{0\}, \max\{|q|,|r|\}\le Q } 
   \vert q\alpha-r|\cdot |q\beta-r|_p
   \ge 1 \right\}
    \end{equation}
    contains a dense $G_{\delta}$ set.
\end{theorem}

We remark that if $|\alpha|<1, \beta\in \mathbb{Z}_p$, then there is equality in the inequality \eqref{eq:Qq}. Indeed by Dirichlet's Theorem for any $Q$
the inequality 
\[
Q |q\alpha-r| \le 1
\]
is soluble in integers $q,r$ with $0<|q|\le Q$, and if
$|\alpha|<1$ then also $|r|\le Q$.
Moreover, for any integers $q,r$ 
we have $|q\beta-r|_p\le \max\{ |q|_p|\beta|_p , |r|_p\}\le \max\{ |\beta|_p , |r|_p\}\le 1$. This shows the reverse inequality.

We can generalize Theorem~\ref{45} to an $S$-arithmetic setting. Given an integer $k\ge 1$ and distinct primes $p_1,\ldots,p_k$, let
\[
\mathcal{Y}:= \mathbb{R}\times \mathbb{Q}_{p_1}\times \cdots \times
\mathbb{Q}_{p_k}.
\]

\begin{theorem}  \label{55}
    Let $p_1,\ldots,p_k$ be distinct primes. Then
    the set
       \begin{equation}  \label{eq:Qq0}
   \left\{ (\alpha,\beta_1,\ldots,\beta_k)\in \mathcal{Y}:\;  \limsup_{Q\to\infty} Q \min_{q,r\in\mathbb{Z}\setminus \{0\}, \max\{|q|,|r|\}\le Q } 
   \vert q\alpha-r|\cdot \prod_{j=1}^{k} |q\beta_j-r|_{p_j}
   \ge 1 \right\}
    \end{equation}
    contains a dense $G_{\delta}$ set.
\end{theorem}

The special case $k=1$ becomes Theorem~\ref{45}.
Our proof below suggests that the set in the theorem has Hausdorff 
dimension at least $1$, independent of $k$. For $k=1$ this agrees
with a bound from~\cite[Section~2]{ichulc} for a similar set.
The claims from~\cite{chinesen} on a similar real problem
suggests stronger that the set is winning and thus of full Hausdorff dimension.

For $k\ge 2$, in~\cite{ichulc} it was asked if an analogue on the fiber $\beta_1=\cdots=\beta_k=0$ holds,
more precisely (interchanging $q$ and $r$ and altering $\alpha$ to $\alpha^{-1}$): For any finite set $S$ of primes, letting $|q|_S=\prod_{p\in S} |q|_{p}$, does the set
\[
\left\{ \alpha\in\mathbb{R}:\; \limsup_{Q\to\infty} Q \min_{q,r\in\mathbb{Z}\setminus \{0\}, \max\{|q|,|r|\}\le Q } 
   \vert q\alpha-r|\cdot |q|_{S}
   >0 \right\}
\]
contain a dense $G_{\delta}$ subset of $\mathbb{R}$? 
Our method 
for Theorem~\ref{55} does not extend in a straightforward way to answer it.
For $k=1$ this reduces to Theorem~\ref{AA} established in~\cite{ichulc}, for general $S$ some weaker version
was established in~\cite[Theorem 3.1 (ii)]{ichulc}.

We enclose a result on the fiber $\alpha=0$
complementing Theorem~\ref{AA}. 

\begin{theorem}  \label{Fib}
    For $\alpha=0$ the set
\[
\{ \beta\in \mathbb{Q}_p: (0,\beta) \; \text{exception to} \; (U.EK+) \}
\]
contains a dense $G_{\delta}$ subset of $\mathbb{Q}_p$.
\end{theorem}

The $S$-arithmetic generalization for $(\beta_1,\ldots,\beta_k)\in \mathbb{Q}_{p_1}\times \cdots \times
\mathbb{Q}_{p_k}$ for any finite set $S=\{p_1,\ldots,p_k\}$ of primes holds
as well by a minor twist in the proof. On the other hand,
in contrast to Theorem~\ref{AA} the analogous claim
on exceptions to (U.EK) fails, see Theorem~\ref{mre} and its proof.

We want to compare our above results with properties for the ordinary approximation problem (EK+).
Firstly, inspired by the setup of Theorem~\ref{55},
we observe that by an analogous argument the $S$-arithmetic generalization of the aforementioned result from~\cite{badbug} for (EK+) holds as well, which can be formulated as follows.

\begin{theorem}  \label{easyth}
    Let $p_1,\ldots,p_k$ be distinct primes and $\alpha,\beta_1,\ldots,\beta_k\in \mathcal{Y}$ be algebraic with a common quadratic irreducible integer
    minimal polynomial. Then 
    \[
    \liminf_{Q\to\infty} Q \min_{q,r\in\mathbb{Z}\setminus \{0\}, \max\{|q|,|r|\}\le Q } 
   \vert q\alpha-r|\cdot \prod_{j=1}^{k} |q\beta_j-r|_{p_j}
   > 0.
    \]
\end{theorem}

We emphasize again that this is for ordinary, not uniform, approximation.
As pointed out, the proof is analogous to~\cite{badbug}, so we omit stating it.
We next highlight that (EK+) and (U.EK+) behave
very differently from a topological point of view, as can be seen
by comparing Theorem~\ref{45} with the following observation.

\begin{theorem}  \label{schach}
    The counterexamples to (EK+) form a dense meager set. 
    The same holds for the more general sets in Theorem~\ref{easyth}.
\end{theorem}

We deduce this via a short 
argument from~\cite{badbug} in~\S~\ref{bb},
it is stated rather for completeness.
    
Now we return to uniform settings and study (U.EK) in more detail.
We introduce a version twisted by a function. 

\begin{definition}

For $\Phi:\mathbb{N}\to (0,\infty)$ any function,
    let 
    \[
      U(\Phi) := \{ (\alpha,\beta)\in \mathbb{R}\times \mathbb{Q}_p :\limsup_{Q\to\infty} \Phi(Q) \inf_{q,r\in\mathbb{Z}, 1\le |q|\le Q } 
   \vert q\alpha-r|\cdot |q\beta-r|_p=0\}.
    \]
\end{definition}

 Similar setups have been considered
 in~\cite[Theorem~2.21 and Theorem~3.1, (ii)]{ichulc},
 however to prove results on the converse implication 
 with positive limsup.
 Therefore here $U(\Phi)$ being large is a stronger claim if $\Phi$
 increases fast, whereas the claims in~\cite{ichulc} were the more
 interesting the smaller $\Phi$ is.
We have the following remarkable strong contrast to Theorem~\ref{45}. 

\begin{theorem}  \label{mre}
    For any $\Phi$ the set $U(\Phi)$ contains
    a dense $G_{\delta}$ set of Hausdorff dimension $1$, hence $U(\Phi)^c$ is meager.
\end{theorem}

By our proof the Hausdorff dimension is presumably at least $3/2$.
Interestingly, the auxiliary set contained in $U(\Phi)$ considered
in the proof is almost identical to the one
used in Theorem~\ref{Fib}, where a converse claim for (U.EK+)
was established.
Note that $\Phi$ can tend to infinity arbitrarily fast.
With $\Phi(Q)= Q$ we get

\begin{corollary} \label{klaro}
    The counterexamples to (U.EK) form a meager set.
\end{corollary}

Recall however Theorem~\ref{AA}. We will prove an $S$-arithmetic
and inhomogeneous generalization of Theorem~\ref{mre} 
in \S~\ref{inho} below.
We have no answer to the following problem.

\begin{problem}
    Do there exist counterexamples to (U.EK) with $\beta\ne 0$?
\end{problem}

Note that Theorem~\ref{AA} applies when $\beta=0$.


\section{Inhomogeneous settings} \label{inho}
We ask if inhomogeneous, $S$-arithmetic versions of our previous results 
on (U.EK), (U.EK+) hold. This leads us to study expressions
\[
\limsup_{Q\to\infty} Q \cdot \inf_{q,r}
   \vert q\alpha-r-\gamma|\cdot \prod_{j=1}^{k} |q\beta_j-r-\rho_j|_{p_j}
\]
with non-zero integers $q,r$ bounded in the infimum as in (U.EK) resp. (U.EK+), with fixed $\gamma\in\mathbb{R}$
and $\rho_j\in \mathbb{Q}_{p_j}$, for $p_j$ given primes.

Before stating our results on these uniform problems, we remark that recent work in~\cite{goro}
shows that for $k=1$ on the fiber $\beta=0$ in the ordinary approximation setting, the union
of counterexample sets in $\mathbb{R}$ inducing positive liminf, with union ranging over all pairs $(\gamma, \rho)\in\mathbb{R}\times \mathbb{Q}_p$, is a Lebesgue nullset.
In short the set
\[
\bigcup_{\gamma,\rho} \{ \alpha\in\mathbb{R}:\; \liminf_{q\to\infty} q \cdot \min_{r\in\mathbb{Z}}
   \vert q\alpha-r-\gamma|\cdot |q-\rho|_{p}>0\}
\]
has zero Lebesgue measure (again $q,r$ need to be interchanged
and $\alpha$ becomes $\alpha^{-1}$ for alignment with above notation). Moreover in~\cite{goro} it is shown that no quadratic irrational number is contained in this set.

We start with the inhomogeneous version of (U.EK) and first remark what happens in the rather pathological case when $\rho_j\notin \mathbb{Z}_{p_j}$.

\begin{theorem}  \label{pth}
With notation as above,
    assume $\min_j |\rho_j|_{p_j} >1$. Then the set
    \begin{equation}  \label{eq:limm}
    \{   
    (\alpha,\boldsymbol{\beta})\in \mathbb{R}\times \prod \mathbb{Z}_{p_j}:    \limsup_{Q\to\infty} Q \cdot \inf_{q,r\in\mathbb{Z}\setminus \{0\}, |q|\le Q}
   \vert q\alpha-r-\gamma|\cdot \prod_{j=1}^{k} |q\beta_j-r-\rho_j|_{p_j} >0       \}
\end{equation}
is of full Haar measure and dense $G_{\delta}$ within the space
$\mathbb{R}\times \prod \mathbb{Z}_{p_j}$.
\end{theorem}

Note that we restrict $\beta_j$ to $p_j$-adic integers.
Actually the result extends to the (in certain cases) larger space
 \[
   \mathcal{S}=\mathcal{S}(\boldsymbol{\rho}):= \left\{ (\alpha,\boldsymbol{\beta})\in \mathcal{Y}: \forall \; j\in \{1,2,\ldots,k\}: \max\{ 1, |\beta_j|_{p_j}\} < |\rho_j|_{p_j} \right\},
   \]
   which indeed satisfies $\mathbb{R}\times \prod \mathbb{Z}_{p_j}\subseteq \mathcal{S}\subseteq \mathcal{Y}$.
   On the other hand, restricting $\rho_j$ in this way is rather unnatural, as the proof will show. It is also 
   underlined by the following converse result: Restricting the
 inhomogenities to $p_j$-adic integers,
it is not hard to prove a fully inhomogeneous and $S$-arithmetic version of Theorem~\ref{mre} in strong contrast to Theorem~\ref{pth}.

  \begin{theorem}  \label{mehr}
  Let $\Phi:\mathbb{N}\to (0,\infty)$ any function and $p_1,\ldots,p_k$ be any primes. 
   For any $\gamma\in\mathbb{R}, \rho_j\in\mathbb{Z}_{p_j}$, $1\le j\le k$,
   the set
          \[
      U(\Phi,\gamma,\boldsymbol{\rho})\!:= \{ (\alpha,\boldsymbol{\beta})\in \mathcal{Y}: \limsup_{Q\to\infty} \Phi(Q) \inf_{q,r\in\mathbb{Z}\setminus\{0\}, |q|\le Q } 
   \vert q\alpha-r-\gamma|\cdot \prod_{j=1}^{k} |q\beta_j-r-\rho_j|_{p_j}=0\}
    \]
    contains a dense $G_{\delta}$ subset of $\mathcal{Y}$
    of Hausdorff dimension $k$.
   \end{theorem}

    Clearly $\Phi(Q)=Q$ again leads to the inhomogeneous, $S$-arithmetic version of (U.EK).
    Presumably the metrical bound can be taken at least 
    $k+1/2$ again.
    Note that here the primes need not be distinct,
   moreover we can allow multiple real linear factors with real $\alpha_j$ and $\gamma_j$ and analogous claims hold, by an analogous proof. 

   We further provide
   a reverse result for the semi-homogeneous case 
   $k=1$ on the fiber $\beta=0$ when $\rho=0$.

   \begin{definition}  \label{padi}
       For $p$ a prime, we call
       \[
       \{ \gamma\in\mathbb{R}:\; \inf_{a\in\mathbb{N}} \Vert p^a \gamma\Vert >0  \}
       \]
       the set of $p$-badly approximable real numbers. Here $\Vert.\Vert$
       denotes the distance to the nearest integer.
   \end{definition}

   These are just the real numbers with absolutely bounded string lengths of consecutive zeros and consecutive digits $(p-1)$ in their base $p$ representation. This set has full Hausdorff dimension, 
   see the proof of Corollary~\ref{ciho} below.
   Our fiber result reads as follows. 

   \begin{theorem}  \label{iho}
       Let $p$ be a prime. Then
       \[
       \bigcap_{\gamma} \mathcal{B}(\gamma),\quad  \mathcal{B}(\gamma):= \left\{ \alpha\in\mathbb{R}:\;
       \limsup_{Q\to\infty} Q \min_{q,r\in\mathbb{Z}\setminus\{0\},\;|q|\le Q} |q\alpha-r-\gamma|\cdot |q|_p >0  \right\}
       \]
       with intersection over all $p$-badly approximable real 
       numbers $\gamma$,
       contains a dense $G_{\delta}$ set and has Hausdorff dimension
       at least $1/2$. 
   \end{theorem}

    \begin{remark}
       An according result for badly approximable $\gamma$ (in place of $p$-badly approximable) can be obtained similarly, however the bound  for the Hausdorff dimension becomes weaker.
   \end{remark}

   \begin{remark} \label{reh2}
   Note that the intersection is uncountable. For fixed $\gamma$,
       the limsup constant in $\mathcal{B}(\gamma)$ 
       can be chosen identical to the
       infimum in Definition~\ref{padi} (thus strictly positive) and still 
       the modified set $\tilde{\mathcal{B}}(\gamma)$ is dense $G_{\delta}$ of Hausdorff dimension at least $1/2$. 
       On the other hand, our method does not provide 
       any improvement of the metrical bound
       for a single $p$-badly approximable $\gamma$
       in place of the intersection.
   \end{remark}

  We explain the relation to the standard inhomogeneous versions of (U.EK+), (U.EK). For (U.EK+), upon 
   interchanging $q,r$, the pairs $(\alpha,\gamma)$ with $\alpha\ne 0$ in Theorem~\ref{iho} satisfy 
   \begin{equation} \label{eq:lico}
\limsup_{Q\to\infty} Q \cdot \min_{q,r\in\mathbb{Z}\setminus\{0\},\;|r|\le Q}
   \vert q\alpha^{-1}-r+\alpha^{-1}\gamma|\cdot |r|_{p} > 0,
\end{equation}
    so $(\tilde{\alpha},\tilde{\gamma}):=(\alpha^{-1},-\alpha^{-1}\gamma)$ is counterexample to the inhomogeneous version of (U.EK+) on the studied 
    fiber $\beta=\rho=0$.
   To see they are in fact counterexamples to (U.EK), 
   we distinguish two cases. 
     If $|r|< 2|\alpha^{-1}|(|q |+|\gamma|)\le C|q|$ for $C:=2(|\alpha^{-1}|+|\gamma|)>0$ fixed
   then $|q|\le Q$ implies $|r|\le CQ$; so if $\theta=\theta(\alpha,\gamma)>0$ denotes the limsup
   constant in \eqref{eq:lico}, then for $Q$ large enough
   applying \eqref{eq:lico} to parameter $\tilde{Q}:=CQ$
   we conclude  
   \[
   Q \cdot \vert q\alpha^{-1}-r+\alpha^{-1}\gamma|\cdot |r|_{p}
   > C^{-1}\frac{\theta}{2}\gg 1.
   \]   
   If otherwise $|r|\ge 2|\alpha^{-1}|(|q |+|\gamma|)$ 
   then by triangle inequality
   \[
   \vert q\alpha^{-1}-r+\alpha^{-1}\gamma|\ge |r|- \vert q\alpha^{-1}+\alpha^{-1}\gamma|
   \ge |r|-\frac{|r|}{2}= \frac{|r|}{2}
   \]
   so
   $Q \cdot \vert q\alpha^{-1}-r+\alpha^{-1}\gamma|\cdot |r|_{p}\ge Q(|r|/2) |r|_p\ge Q/2\to\infty$ as well.


   Theorem~\ref{iho} complements the analogous result for the 
   case $\gamma=0$ in Theorem~\ref{AA} obtained in~\cite{ichulc}, the proof 
   also uses a similar strategy. We can further infer from Theorem~\ref{iho} the following product space (doubly metric) result, proved in~\S~\ref{pfiho}.

   \begin{corollary}  \label{ciho}
       For any prime $p$, the set
       \[
       \Gamma_p:= \left\{ (\alpha,\gamma)\in\mathbb{R}^2:\;
       \limsup_{Q\to\infty} Q\min_{q,r\in\mathbb{Z},\;|q|\le Q}|q\alpha-r-\gamma|\cdot |q|_p >0  \right\}
       \]
       contains a dense $G_{\delta}$ set of $\mathbb{R}^2$ and has Hausdorff dimension at least $3/2$.
   \end{corollary}

   
   The Hausdorff bound seems to be the optimum outcome of the method, however again in view of~\cite{chinesen} we rather believe the Hausdorff 
   dimension is full. Similar to Remark~\ref{reh2}, we do not know if the exact bound $3/2$ (or possibly even full dimension) persists for some fixed 
   positive limsup constant. On the other hand, our proof shows that
   the dense $G_{\delta}$ property is preserved when we prescribe 
   some small enough positive lower bound in the definition of $\Gamma_p$.

We turn to inhomogeneous, $S$-arithmetic generalizations
of (U.EK+). If $\min_j |\rho_j|_{p_j} >1$ then the according sets
are dense $G_{\delta}$ within $\mathbb{R}\times  \prod \mathbb{Z}_{p_j}$ by Theorem~\ref{pth} a fortiori, however
we identified this as a rather unnatural setup. Also the fiber result
Theorem~\ref{iho} applies. However,
we cannot prove a satisfactory fully inhomogeneous version
of Theorems~\ref{45},~\ref{55} and pose this as a problem.

 \begin{problem}  \label{pro2}
 Is the following true:
       Let $p_1,\ldots,p_k$ be any distinct primes and $\gamma\in\mathbb{R}$ and $\rho_j\in\mathbb{Q}_{p_j}$, $1\le j\le k$, arbitrary.
       Then
    the set 
       \begin{equation*}  
    \left\{ (\alpha,\boldsymbol{\beta})\in \mathcal{Y}:\; \limsup_{Q\to\infty} Q \min_{q,r\in\mathbb{Z}\setminus \{0\}, \max\{|q|,|r|\}\le Q } 
   \vert q\alpha-r-\gamma|\cdot \prod_{j=1}^{k} |q\beta_j-r-\rho_j|_{p_j}
   >0 \right\}
    \end{equation*}
    contains a dense $G_{\delta}$ set.
   \end{problem}


   Even for $k=1$, the proof of the prerequisite 
   Lemma~\ref{l1} below appears not to extend
   in a natural way. 
However, we can prove a satisfactory result when the inhomogeneous terms are free variables. Let
   \[
   \mathcal{Z}= \mathbb{R}\times \mathbb{R}\times \prod_{j=1}^{k} \mathbb{Q}_{p_j}\times \prod_{j=1}^{k} \mathbb{Q}_{p_j}\cong\;
   \mathbb{R}^2\times \prod_{j=1}^{k} \mathbb{Q}_{p_j}^{2}.
   \]

   \begin{theorem}  \label{inhot}
       Let $p_1,\ldots,p_k$ be any distinct primes and derive $\mathcal{Z}$ as above. The set
       \[
       \left\{ (\alpha,\gamma,\boldsymbol{\beta},\boldsymbol{\rho})\in \mathcal{Z}:\; \limsup_{Q\to\infty} Q \min_{q,r\in\mathbb{Z},\;\max\{|q|,|r|\}\le Q} 
   \vert q\alpha-r-\gamma|\cdot \prod_{j=1}^{k} |q\beta_j-r-\rho_j|_{p_j} \ge \frac{1}{2} \right\}
    \]
    contains a dense $G_{\delta}$ set.
   \end{theorem}

   Note that the generalization to (U.EK) setting fails 
   in view of Theorem~\ref{mehr}.
   We believe the limsup constant may be taken $1$ as in
   Theorems~\ref{45},~\ref{55}. The proof follows a similar outline as for Theorems~\ref{45},~\ref{55}, but here additional work is required to exclude some pathological case, which is also the underlying reason for the weaker limsup bound.
   Via our proof,
   heuristics suggest that the set has Hausdorff dimension
   at least $2$.
   Note that if Problem~\ref{pro2} has a positive answer, the dimension is at least $k+1$, subject to the metrical heuristics for Theorem~\ref{55} even the lower bound $k+2$ holds.

\section{General comments on the proofs}
  
To prove the dense $G_{\delta}$ property of a set appearing in our claims, we usually show in a separate lemma that it contains some auxiliary set, defined by a certain easier Diophantine approximation property. For this smaller auxiliary set it is usually straightforward to check that it is dense $G_{\delta}$;
sometimes we directly look at the original set to obtain the $G_{\delta}$ property and use the auxiliary set only to prove the density (for Corollary~\ref{ciho}). 
The most interesting and complicated among the arising auxiliary sets are those occurring in the lemmas of~\S~\ref{s6}. A rigorous study of these sets with respect to metrical theory would be of independent interest. We want to say a few more words 
on the proof of Theorem~\ref{inhot}.
Surprisingly, it uses an estimate obtained
in~\cite{ichulc} based on Erd\H{o}s-Turan inequality on the cardinality of product sets in the prime residue ring $\mathbb{Z}/(n\mathbb{Z})$
for $n$ a prime, to exclude some pathological behavior.
The setting in which it is applied here is very different from~\cite{ichulc}. The construction requires the inhomogeneous terms $\gamma\in\mathbb{R}, \rho_j\in\mathbb{Q}_{p_j}$ 
to be related in a certain way, which prevents us from applying it to solve Problem~\ref{pro2}.

\section{Proof of Theorems~\ref{mre},~\ref{mehr}}

\subsection{Proof Theorem~\ref{mre}}
We show

\begin{lemma} \label{within}
    For a dense $G_{\delta}$ set $\Omega\subseteq \mathbb{Q}_p$ the set
    $\mathbb{R}\times \Omega$ lies in $U(\Phi)$.
\end{lemma}

This clearly implies Theorem~\ref{mre}, since 
when $\Omega=\cap O_j$
for open dense $O_j\subseteq \mathbb{Q}_p$, then $U(\Phi)\supseteq \cap (\mathbb{R}\times O_j)$ also contains a dense $G_{\delta}$ set
in $\mathbb{R}\times \mathbb{Q}_p$. The lower bound $1$ for the Hausdorff dimension is also clear.

\begin{proof}
Let us restrict to $\beta\in \mathbb{Z}_p$ first. Let $\epsilon>0$.
(We may just consider $\epsilon=1$.)
    Let $\Omega$ be the set of $\beta\in\mathbb{Z}_p$ such that
    \begin{equation}  \label{eq:ipo}
    |\beta - N|_p < N^{-1-\epsilon}
    \end{equation}
    has arbitrarily large solutions in integers $N\in\mathbb{N}$.
    
    This can be written as a countable intersection
    \[
    \Omega = \bigcap_{k
    \ge 1}\bigcup_{N\ge k} \mathcal{U}_{N^{-1-\epsilon}}(N)  
    \]
    where $\mathcal{U}_{\delta}(t)=\{ \xi\in\mathbb{Q}_p: |\xi-t|_p<\delta\}$ denotes the open $\delta$ ball
    around $t\in\mathbb{Q}_p$. Thus $\Omega$ is a $G_{\delta}$ set.
    Moreover $\Omega$ is dense in $\mathbb{Z}_p$. Indeed 
    since $\mathbb{Z}$ is dense in $\mathbb{Z}_p$,
    in any open set $\mathcal{O}=\mathcal{O}_1$ we find an arbitrarily small ball 
    $\mathcal{O}_2\subseteq \mathcal{O}_1$
    around some $N_1\in \mathbb{Z}$ 
    contained in $\mathcal{O}_1$, we can assume the radius is
    smaller than $N_1^{-1-\epsilon}$. Then starting with  $\mathcal{O}_2$ we apply the same argument with 
    a new integer $N_2>N_1$ center of some ball $\mathcal{O}_3\subseteq \mathcal{O}_2$ of radius $N_2^{-1-\epsilon}$
    and so on,
    to construct a sequence of nested contracting compact and open balls
    (note that $p$-adic balls are clopen)
    converging to a point in $\mathcal{O}\cap \Omega$ which equals the $p$-adic limit of the sequence $N_j$.

    We show next that for any $\alpha\in \mathbb{R}$ 
    and $\beta\in\Omega$ the
    pair $(\alpha, \beta)$ lies in $U(\Phi)$. Indeed 
    if $Q>0$ is any positive integer, by \eqref{eq:ipo}
    there exist arbitrarily large $N>\Phi(Q)^{2/\epsilon}$ such that
    \[
    |1\cdot \alpha - N|\cdot |1\cdot \beta - N|_p\cdot \Phi(Q) \le 
    (N+|\alpha|) N^{-1-\epsilon}\cdot \Phi(Q)\ll_{\alpha} N^{-\epsilon}\cdot \Phi(Q) < N^{-\epsilon/2}
    \]
    hence the quantity is arbitrarily small. This argument shows via taking
    integer pairs $(q,r)=(1,N)$, that all $(\alpha,\beta)$ above lie in $U(\Phi)$.
This completes the argument for $\mathbb{Z}_p$.
     Finally, if $|\beta|_p>1$ a similar argument applies, 
     we basically just need to replace 
     the left hand side in \eqref{eq:ipo}
     by $|p^h\beta- N|_p$ to get $|\beta|_p=p^{h}$ thus density
     in $p^{-h}\mathbb{Z}_p$, for given $h\ge 1$.
\end{proof}

\begin{remark}
    When trying 
    to prove the false claim of $U(\Phi)^c$ being dense $G_{\delta}$ via
    mimicking the proof for the $G_{\delta}$ property from \S~\ref{bell} below, the according set
 \[
    \mathcal{H}_{\delta}^{-}(Q):= \{ (\alpha,\beta)\in \mathbb{R}\times \mathbb{Q}_p: 
    \vert q\alpha-r|\cdot |q\beta-r|_p\le \delta\; \text{for some}\; q,r: |q|\le Q\}
    \]
is now an infinite union of closed sets, as $r$ is unbounded, hence need not be closed and indeed is not.
\end{remark} 

\begin{remark}
    The weaker estimate $|\beta - N|_p=o(N^{-1})$ in place of \eqref{eq:ipo} is sufficient for the proof above. For metrical theory this may be of interest.
\end{remark}

  \subsection{Proof Theorem~\ref{mehr}}
     Given a prime $p$, consider the shift the set in \eqref{eq:ipo} below by $\rho\in\mathbb{Z}_p$, that is consider the set $\Omega=\Omega(\rho)\subseteq \mathbb{Q}_p$ of $\beta$ for which
     \begin{equation}  \label{eq:ipo2}
    |\beta - N-\rho|_p < N^{-1-\epsilon}
    \end{equation}
    has a solution for arbitrarily large $N$. 
    By a very similar argument as above,
    this is again
    dense $G_{\delta}$ in 
    $\mathbb{Z}_p$. Again considering instead $|p^h\beta - N-\rho|_p$
    to obtain $|\beta|_p=p^{h}$ for given $h$, we get density in the entire space $\mathbb{Q}_p$.
 Now we consider the $\beta_1=\beta, \rho=\rho_1$ for $p=p_1$ as in \eqref{eq:ipo2} and
   arbitrary $\beta_2,\ldots,\beta_k$. Then we can estimate
   \[
   |1\cdot \beta_j - N - \rho_j|_{p_j}\le 
   \max\{ |\beta_j|_{p_j}, |\rho_j|_{p_j}, 1 \}\ll 1, \qquad 2\le j\le k,
   \]
   so similarly as above the entire product in the definition
   of $U(\Phi,\gamma,\boldsymbol{\rho})$
   can again be estimated by $\ll N\cdot N^{-1-\epsilon}\to 0$. This shows that $\mathbb{R}\times \Omega\times \prod_{j=2}^{k} \mathbb{Q}_{p_j}$ is contained in $U(\Phi,\gamma,\boldsymbol{\rho})$ for some dense $G_{\delta}$ subset
   $\Omega\subseteq \mathbb{Q}_{p_1}$, hence $U(\Phi,\gamma,\boldsymbol{\rho})$ contains some 
   dense $G_{\delta}$ subset of $\mathcal{Y}$ as well. The metrical claim is also an immediate consequence. 

   As for the comment below Theorem~\ref{mehr}, if we have $M$ pairs of real number $\alpha_j$ and $\gamma_j$, $1\le j\le M$, we need to alter the exponent
   in \eqref{eq:ipo2} to $-M-\epsilon$ and then the same argument applies.

\section{
Proof of Theorem~\ref{Fib}}  \label{s6}

For $\beta\in \mathbb{Z}_p$
we get this as combination of the following two claims, the
general case $\beta\in \mathbb{Q}_p$ follows very similarly (adjusting the left side of \eqref{eq:ocker} below by multiplying
a suitable factor on $\beta^{-1}$).

\begin{lemma} \label{doch}
    Let $\epsilon>0$. Assume $\beta\in \mathbb{Z}_p$ is such that for an integer sequence $|q_k|\to\infty$ we have
    \begin{equation} \label{eq:ocker}
    |q_k - \beta^{-1}|_p <\frac{|q_k|^{-2}}{2+\epsilon}.
    \end{equation}
    Then $(0,\beta)$ is counterexample to (EK+).
\end{lemma}



\begin{lemma}
    The set in Lemma~\ref{doch} contains a dense $G_{\delta}$ subset
    of $\mathbb{Z}_p$.
\end{lemma}

 The latter lemma is proved analogously to Lemma~\ref{within} with minor adjustments, we therefore omit the proof. 



\begin{proof} [Proof of Lemma~\ref{doch}]
%
Let $\xi=\beta^{-1}$. Let $Q_k=|q_k|-1$ for large $k$. Now by assumption \eqref{eq:ocker}
\[
|q_k\beta-1|_p =|q_k-\xi|_p< |q_k|^{-2}/(2+\epsilon) < Q_k^{-2}/(2+\epsilon/2).
\]
Let $(q,r)\in\mathbb{Z}^2$ with $0<\min\{ |r|, |q|\}\le \max\{ |r|, |q|\}\le Q_k$
arbitrary. By $|q|\le Q_k<|q_k|$ 
we have that $(q,r)$ and $(q_k,1)$ are linearly independent.
Hence by~\cite[Lemma~4.1]{ichbug} 
we have
\begin{align} \label{eq:null}
|r\xi-q|_p &\ge \frac{1}{2} \max\{ |q_k|,1\}^{-1} \max\{ |r|, |q|\}^{-1}=  \frac{1}{2} |q_k|^{-1} \max\{ |r|, |q|\}^{-1}
\\ &\gg Q_k^{-1} \max\{ |r|, |q|\}^{-1}\nonumber \ge Q_k^{-2}\gg |q_k-\xi|_p. \nonumber
\end{align}
Now $rq_k\ne q$ since $|q|\le Q_k<|q_k|\le |rq_k|$.
Consequently we get
\[
|rq_k-q|_p \ge 
\frac{1}{|rq_k-q|}\ge \frac{1}{|r|(Q_k+1)+Q_k}\ge  \frac{1}{(|r|+2)Q_k}\gg |r|^{-1}Q_k^{-1}.
\]
On the other hand by 
\eqref{eq:null} and since $|r|_p\le 1$
as $r\in\mathbb{Z}\subseteq \mathbb{Z}_p$
\begin{align*}
|rq_k-q|_p &=| (r\xi-q)+r(q_k-\xi) |_p \\
&\le \max\{ |r\xi-q|_p, |r(q_k-\xi)|_p \}\\
&\le \max\{ |r\xi-q|_p, |q_k- \xi|_p \}\\
&= \max\{ |r\xi-q|_p, |q_k- \xi|_p \}\\
&\ll |r\xi-q|_p.
\end{align*}
Combining gives 
\[
|r\xi-q|_p \gg \frac{1}{|r|Q_k}
\]
thus
\[
Q_k |0\cdot q-r|\cdot |\beta q-r|_p = |\beta|_p\cdot Q_k |r|\cdot |r\xi-q|_p=Q_k |r|\cdot |r\xi-q|_p\gg 1.
\]
Since $(q,r)$ was arbitrary with $0<\max\{ |r|, |q|\}\le Q_k$ and all implied constants are independent of $k$, we are done.
\end{proof}

\section{Proof of Theorems~\ref{45}, \ref{55}, \ref{inhot} }  \label{bell}

Let us first prove Theorem~\ref{45} in detail 
and then discuss the few changes 
required for the more general Theorems~\ref{55},~\ref{inhot}.

\subsection{Proof of Theorem~\ref{45}}  \label{se45}
Let us fix the notation
\[
\mathcal{E}_h =\{ (\alpha,\beta)\in \mathbb{R}\times \mathbb{Q}_p: \limsup_{Q\to\infty} Q \min_{q,r\in\mathbb{Z}\setminus \{0\}, \max\{|q|,|r|\}\le Q } 
   \vert q\alpha-r|\cdot |q\beta-r|_p
   \ge h \}.
\]
We have to prove $\mathcal{E}_1$ contains 
a dense $G_{\delta}$ set.

Proof density of $\mathcal{E}_1$: 
We first show the claim for $\mathcal{E}_{1-\epsilon}$ for arbitrarily small $\epsilon>0$.
This follows by combination of the next two lemmas.

\begin{lemma} \label{l1}
    For $\epsilon>0$ and $A>0,B>0$ parameters, there exists $c= c_0(\epsilon, A, B)>0$ so that the following holds: For
    any given $(\alpha,\beta)\in \mathbb{R}\times \mathbb{Q}_p$ 
    with $|\alpha|\le A$ and $|\beta|_p\le B$, for 
    which there exist coprime integer 
pairs $m,n$ with arbitrarily large $n>0$ such that
\begin{equation}  \label{eq:jar}
|\alpha-m/n| < cn^{-2}, \qquad |\beta-m/n|_p < cn^{-2},
\end{equation}
the pair $(\alpha,\beta)$ lies in $\mathcal{E}_{1-\epsilon}$.
\end{lemma}

We remark that for $\beta=0$ we cannot have \eqref{eq:jar} for any $\alpha$.
Hence the method in this section does not imply Theorem~\ref{AA}.

\begin{lemma}  \label{l2}
    For each $c>0$, the pairs satisfying \eqref{eq:jar} 
    for $m,n$ with arbitrarily large $n$ are dense in $\mathbb{R}\times \mathbb{Q}_p$.
\end{lemma}

Presumably the set in \eqref{eq:jar} has Hausdorff
dimension $1$ for any $c>0$. The upper bound $1$ can be proved by a standard Borel-Cantelli argument, however the more interesting lower bound would need more effort. 

\begin{proof}[Proof of Lemma~\ref{l1}]
Fix for now arbitrary $c>0$ and large $n$ as in \eqref{eq:jar}, and let
\begin{equation} \label{eq:inplo}
Q=n-1. 
\end{equation}
Since $qm-rn\ne 0$ for any integers $|q|\le Q<n$ and $r$, we have
\begin{align}
|q(m/n)-r|\cdot |q(m/n)-r|_p &= \frac{|qm-nr| \cdot |qm-nr|_p}{n|n|_p} \ge \frac{|qm-nr| \cdot |qm-nr|_p}{n} \label{eq:FFF}\\
&\ge n^{-1}> (1-\epsilon/2)Q^{-1},  \nonumber
\end{align}
if $n\ge n_0(\epsilon)$ was chosen large enough. Now we estimate the error terms obtained from replacing $m/n$ by $\alpha$ respectively $\beta$. By \eqref{eq:jar},
we may write
\[
\alpha = m/n + \epsilon_1, \qquad \beta= m/n+\epsilon_2
\]
for some $\epsilon_1\in\mathbb{R}$, $\epsilon_2\in\mathbb{Q}_p$
with $|\epsilon_1|<cn^{-2}$ and $|\epsilon_2|_p<cn^{-2}$.
Now since 
\begin{align*}
&(q\alpha-r)\cdot |q\beta-r|_p \\
&= 
[(q(m/n)-r)+q\epsilon_1]\cdot |(q(m/n)-r)+ q\epsilon_2|_p \\
&=[(q(m/n)-r)+q\epsilon_1]\cdot [|q(m/n)-r|_p+ \epsilon_3]
\end{align*}
with $\epsilon_3\in\mathbb{R}$ such that
$|\epsilon_3|\le |q\epsilon_2|_p\le |\epsilon_2|_p<cn^{-2}$,
now expanding gives
\[
(q\alpha-r)\cdot |q\beta-r|_p=(q(m/n)-r) |q(m/n)-r|_p 
+ (q(m/n)-r) \epsilon_3
+ q\epsilon_1 |q(m/n)-r|_p
+q\epsilon_1 \epsilon_3,
\]
hence subtracting the first term on the right hand side and triangle inequality yields
\[
||q\alpha-r|\cdot |q\beta-r|_p - |q(m/n)-r|\cdot |q(m/n)-r|_p|\le
|q(m/n)-r|\cdot |\epsilon_3| + |q\epsilon_1|\cdot |q(m/n)-r|_p+
|q\epsilon_1 \epsilon_3|.
\]
We check that all right hand side terms are small.
For the first term since $|q|,|r|\le Q< n$ and $|\alpha-m/n|<cn^{-2}<1$ we get
 \begin{equation}  \label{eq:Qqr}
|q(m/n)-r|\cdot |\epsilon_3|\le (|q|(1+|\alpha|)+|r|) cn^{-2}
\le (2+|\alpha|)cn^{-1}\ll_{A} cQ^{-1}. 
\end{equation}
For the second term note that we can for large $n$ assume $|m/n|_p=|\beta|_p\le B$ and $B\ge 1$,
hence $|n^{-1}|_p\le \max\{ 1,B\}=B$. Thus we get
\[
|q\epsilon_1|\cdot |q(m/n)-r|_p \le n\cdot cn^{-2} |qm-rn|_p/|n|_p \le  Bcn^{-1}\le BcQ^{-1}.
\]
The third term can be estimated
\[
|q\epsilon_1 \epsilon_3|\le n cn^{-2}cn^{-2}= c^2 n^{-3}\le Q^{-3}.
\]
Thus
\[
Q\cdot \left| |q\alpha-r|\cdot |q\beta-r|_p - |q(m/n)-r|\cdot |q(m/n)-r|_p\right| \ll_{A,B} c,
\]
with a uniform implied constant.
Choosing $c>0$ small enough, we may make this smaller than $\epsilon/2$, and combined with \eqref{eq:FFF} when considering sequences $n,Q\to\infty$ as above we conclude 
\begin{equation} \label{eq:Rr}
  \limsup_{Q\to\infty} Q \min_{q,r\in\mathbb{Z}\setminus \{0\}, \max\{|q|,|r|\}\le Q } 
   \vert q\alpha-r|\cdot |q\beta-r|_p
   \ge 1-\epsilon.
\end{equation}
%
%
%
Hence \eqref{eq:jar} for a pair $(\alpha,\beta)$ indeed implies $(\alpha,\beta)\in \mathcal{E}_{1-\epsilon}$.
\end{proof}

\begin{proof}[Proof of Lemma~\ref{l2}]
By $\mathbb{Q}_p= \cup_{j\ge 0} p^{-j} \mathbb{Z}_p$ we may assume $|\beta|_p\le 1$ by a short argument, we omit details. Then
we can reduce the problem to showing that
    $\{ (m/n,m/n): m,n\in\mathbb{Z}\}$ with $p\nmid n$ are dense in
    $\mathbb{R}\times \mathbb{Z}_p$. Indeed, if this is true, then
    we conclude by
    choosing step by step a sequence of nested open balls $(\mathcal{O}_i)_{i\ge 1}$ with radius smaller $cn_i^{-2}$ around such $(m_i/n_i,m_i/n_i)$ viewed in $\mathbb{R}\times \mathbb{Q}_p$, with respect to maximum norm. The limit pair $(\alpha,\beta)$ will satisfy 
    \eqref{eq:jar} and
    lie in $\mathcal{O}_1$ which is arbitrary, hence the set is dense. 
    
    To show the claimed density, let $(s,t)\in \mathbb{R}\times \mathbb{Q}_p$ with $s\ne 0, t\ne 0$ be arbitrary. We may assume 
    $|t|_p=1$, since if it holds 
    $(s/|t|_p, t/|t|_p)$ is limit of rational approximations $(m/n,m/n)$, then the original pair $(s,t)$ is limit of rationals $|t|_p(m/n,m/n)$. We may further assume $s>0$. Let $\varepsilon=p^{-f}>0$ with $f\ge 1$ arbitrary and derive $\epsilon=\varepsilon/s$.
    Given any large $n$, for any $m\in I:=[(1-\epsilon) ns,(1+\epsilon)ns]$
    we have $|m/n-s|<\epsilon s=\varepsilon$.
    Let $u/v$ be a rational approximation of $t$ so that
    $|u/v-t|_p<\varepsilon$. If we can show
    that we can choose $m,n$ so that 
    \[
    |u/v-m/n|_p < \varepsilon
    \]
    then
    $|m/n-t|_p\le \max\{ |u/v-m/n|_p, |u/v-t|_p\}< \varepsilon$ as desired.
    To see this can be reached, first we can assume
    $\varepsilon$ is small enough so that 
    $|u/v|_p=|m/n|_p=|t|_p=1$, so $p$ does not divide any of $u,v,m,n$. 
    Then
    \[
     |u/v-m/n|_p= \frac{ |un-vm|_p }{ |v|_p |n|_p }=|un-vm|_p.
    \]
    Now if $n$ was chosen large enough that the interval length
    $2\epsilon ns$ of $I$ exceeds $p^f$, that is
    $n> p^f/(2\epsilon s)$,
    then we may choose $m\in I$ so that $p^f$ divides $un-vm$
    by choosing $m\equiv un\cdot v^{-1}\bmod p^f$ within $I$.
    Then indeed $|u/v-m/n|_p\le p^{-f}=\varepsilon$.
   \end{proof}

        Proof $G_{\delta}$ of $\mathcal{E}_1$:
        Again we first show the claim 
        for $\mathcal{E}_{1-\epsilon}$.
        First we show it for the set in \eqref{eq:Rr}.
        For fixed $Q\ge 1$ and $\delta>0$ the set
    \[
    \mathcal{H}_{\delta}(Q):= \{ (\alpha,\beta)\in \mathbb{R}\times \mathbb{Q}_p: 
    Q\vert q\alpha-r|\cdot |q\beta-r|_p\le \delta\; \text{for some}\; q,r: \max\{|q|,|r|\}\le Q\}
    \]
    is closed.
    Indeed, for a fixed pair $q,r$ the according fiber
    set $\mathcal{H}_{\delta,q,r}(Q)$
    is closed as the
    preimage of $[-\delta,\delta]$ under a continuous map
    $\mathbb{R}\times \mathbb{Q}_p\to \mathbb{R}$. Hence
    the finite union over all $|q|,|r|\le Q$ is also closed.
    Thus any set
    \[
    \mathcal{F}_{\delta}(Q_0):= \bigcap_{Q\ge Q_0} \mathcal{H}_{\delta}(Q)
    \]
    is closed as well. Thus the set
    \[
    \Sigma_{\delta}:= \bigcup_{Q_0\ge 1} \Sigma(Q_0)
    \]
    is an $F_{\sigma}$ set. Its complement $\Sigma_{\delta}^c$ contains the 
    set of $(\alpha, \beta)\in \mathbb{R}\times \mathbb{Q}_p$ satisfying
   \begin{equation} \label{eq:sat1}
    \limsup_{Q\to\infty} Q \min_{q,r\in\mathbb{Z}\setminus \{0\}, \max\{|q|,|r|\}\le Q } 
   \vert q\alpha-r|\cdot |q\beta-r|_p > \delta > 0
    \end{equation}
    and is by construction a $G_{\delta}$ set.
    Now for $\delta=1-\epsilon/2$ the set in \eqref{eq:sat1} is contained in $\mathcal{E}_{1-\epsilon}$, hence $\mathcal{E}_{1-\epsilon}$ contains a $G_{\delta}$ set.
    
    From combination of the above results,
    we see that for any $\epsilon>0$ the set 
    $\mathcal{E}_{1-\epsilon}$ contains a dense $G_{\delta}$ set.
    For simplicity assume $\mathcal{E}_{1-\epsilon}$ itself is a dense $G_{\delta}$ set, otherwise take the according subsets.
    Finally
we can write $\mathcal{E}_{1}$ as countable intersection
of sets $\mathcal{E}_{1-1/k}$ over $k\ge 1$ integers, so by Baire's Theorem this set is dense $G_{\delta}$ as well. Thus Theorem~\ref{45} is proved.

\begin{remark}
    We used in \eqref{eq:Qqr} that we are dealing with sets
    of type (U.EK+). Indeed if we cannot bound $|r|$ from above
    as is the case in (U.EK), then this estimate does not work.
    Indeed it can also be shown directly that the set in \eqref{eq:jar}
    contains a $G_{\delta}$ set, hence by Theorem~\ref{mre} the proof above cannot
    work for (U.EK).
\end{remark}

\subsection{Twists for Theorem~\ref{55} }
To proof Theorem~\ref{55}, we require the two lemmas below generalizing Lemma~\ref{l1}, \ref{l2}. Write $\boldsymbol{\beta}=(\beta_1,\ldots,\beta_k)\in \prod\mathbb{Q}_{p_j}$ and
\begin{equation} \label{eq:eset}
\mathcal{E}_{h,k} =\{ (\alpha,\boldsymbol{\beta})\in \mathcal{Y}: \limsup_{Q\to\infty} Q \min_{q,r\in\mathbb{Z}\setminus \{0\}, \max\{|q|,|r|\}\le Q } 
   \vert q\alpha-r|\cdot \prod_{j=1}^{k} |q\beta_j-r|_{p_k}
   \ge h \}.
\end{equation}

\begin{lemma}  \label{l3}
    For $\epsilon>0$ and $A>0,B>0$ parameters, there exists $c= c_0(\epsilon, A, B)>0$ so that the following holds: For
    any given $(\alpha,\boldsymbol{\beta})\in \mathbb{R}\times \prod\mathbb{Q}_{p_j}$ 
    with $|\alpha|\le A$ and $|\beta|_{p_j}\le B$ for $1\le j\le k$, for 
    which there exist coprime integer 
pairs $m,n$ with arbitrarily large $n>0$ such that
\begin{equation}  \label{eq:jar0}
|\alpha-m/n| < cn^{-2}, \qquad |\beta_j-m/n|_{p_j} < cn^{-2},\; (1\le j\le k),
\end{equation}
the tuple $(\alpha,\boldsymbol{\beta})$ lies in $\mathcal{E}_{1-\epsilon,k}$.
\end{lemma}


The proof is analogous to Lemma~\ref{l1}. Indeed,
for the main term, the analogue of \eqref{eq:FFF} still holds, as
\begin{align} \label{eq:Ai}
|qm-nr| \cdot \prod_{j=1}^{k} |qm-nr|_{p_j}\ge 1
\end{align}
for any distinct primes $p_1,\ldots,p_k$ since $qm-rn\ne 0$.
The estimates for error terms, now involving  $\epsilon_1,\ldots,\epsilon_{k+1}$ (and later a derived $\epsilon_{k+2}$),
work basically analogously too using \eqref{eq:jar0},
and the conclusion is analogous as well.
We leave details to the reader.

\begin{lemma}  \label{l4}
    For each $c>0$, the tuples satisfying \eqref{eq:jar0} 
    for $m,n$ with arbitrarily large $n$ are dense in $\mathcal{Y}$.
\end{lemma}

The proof is again analogous to Lemma~\ref{l2}. We start
with tuples $(m/n,m/n,\ldots,m/n)$ viewed in $\mathcal{Y}$ and conclude from their density. 
To prove this density result, arguing similarly as in Lemma~\ref{l2},
we now need to choose $m\equiv u_j n\cdot v_j^{-1}\bmod p_j^{f_j}$ 
simultaneously for all $1\le j\le k$, which still works when $n$ 
was chosen large enough so that $|I|$ exceeds $\prod p_j^{f_j}$, using Chinese Remainder Theorem.
Again we want to leave details to the reader.

\subsection{Twists for Theorem~\ref{inhot} }

Again we need the following variants of Lemmas~\ref{l1}, \ref{l2}.
Extending by abuse of notation the sets $\mathcal{E}_{h,k}$ from \eqref{eq:eset} naturally to our new domain
$\mathcal{Z}$, the first lemma reads as follows.

\begin{lemma}  \label{l30}
    For $\epsilon>0$ and $A>0,B>0$ parameters, there exists $c= c_0(\epsilon, A, B)>0$ so that the following holds: Assume $(\alpha,\gamma,\boldsymbol{\beta},\boldsymbol{\rho})\in \mathcal{Z}$ 
    with $|\alpha|, |\gamma|\le A$ and $|\beta_j|_{p_j}, |\rho_j|_{p_j}\le B$ for $1\le j\le k$, are such that there exist coprime integer 
triples $m_1,m_2,n$ with arbitrarily large $n>0$ prime such that
\[
|\alpha-m_1/n| < cn^{-2}, \qquad |\beta_j-m_1/n|_{p_j} < cn^{-2},\; (1\le j\le k),
\]
and
\[
|\gamma-m_2/n| < cn^{-1}, \qquad |\rho_j-m_2/n|_{p_j} < cn^{-2},\; (1\le j\le k),
\]
and for any integers $|q|, |r|<(1/2-\epsilon)n$ (not both $0$ if $m_2=0$) we have
\begin{equation} \label{eq:diekon}
qm_1-nr-m_2\ne 0.
\end{equation}
Then the tuple $(\alpha,\gamma,\boldsymbol{\beta},\boldsymbol{\rho})$ lies in $\mathcal{E}_{1/2-\epsilon,k}$.
\end{lemma}

The restriction to $n$ a prime is for convenience in the proof
and presumably not needed, similarly we believe the index constant can 
be taken $1-\epsilon$ in place of $1/2-\epsilon$.
Note that indeed the exponent for $\gamma-m_2/n$ can 
be chosen $-1$ in place of $-2$.
Standard results for weighted approximation, see for example 
Rynne~\cite{rynne},
suggest that the set
in Lemma~\ref{l30} has Hausdorff dimension $2$. For simplicity
let us ignore condition \eqref{eq:diekon} which generically should hold. Then
indeed, our problem in Rynne's notation
appears to be similar to the real
approximation problem with exponents $(1,1,\ldots,1,0)$
with $2k+1$ entries $1$ 
(corresponding to weight vector $(\infty,1,1,\ldots,1)$), but with restrictions for numerators that should induce
a replacement of $m+1=2k+3$ by $2+1=3$ 
in the numerator of Rynne's formula, which yields $(3+1)/(1+1)=2$ as Hausdorff dimension. We want to leave a rigorous proof
of this as an open problem.

\begin{lemma}  \label{l40}
    For each $c>0$, the tuples satisfying the properties
    of Lemma~\ref{l30} are dense in $\mathcal{Z}$.
\end{lemma}

The proofs of Lemmas~\ref{l30},~\ref{l40} and the deduction of Theorem~\ref{inhot}
are again similar to \S~\ref{se45}. However,
there is some notable twist regarding \eqref{eq:diekon}: 
For Lemma~\ref{l30},
similar to \eqref{eq:Ai}, again unless $qm_1-nr-m_2=0$, we accordingly get
\begin{align*} 
|qm_1-nr-m_2| \cdot \prod_{j=1}^{k} |qm_1-nr-m_2|_{p_j}\ge 1
\end{align*}
as above. However,
$qm_1-nr-m_2=0$ is excluded by assumption \eqref{eq:diekon}
if we choose $Q=(1/2-\epsilon)n-1$ in place of \eqref{eq:inplo}.
The remainder of the proof of Lemma~\ref{l30} is very similar
to the homogeneous version Lemma~\ref{l1}, by our choice of $Q$ we derive asymptotically the limsup constant $1/2-\epsilon$ claimed in the lemma, in both cases
$qm_1-nr-m_2\ne 0$ and $qm_1-nr-m_2=0$.

We explain how to modify the proof of Lemmas~\ref{l2}, \ref{l4} to derive Lemma~\ref{l40},
taking this new condition \eqref{eq:diekon} into account.
For simplicity let us assume $k=1$ and write $p_1=p$, $\beta=\beta_1$, $\rho=\rho_1$, 
the general case works similarly using Chinese Remainder Theorem
as for Lemma~\ref{l4}. By the same argument
as in Lemma~\ref{l2}, it suffices 
to show density of $\{ (m_1/n, m_1/n, m_2/n, m_2/n): m_1, m_2, n\in \mathbb{Z}\}$ viewed in $\mathcal{Z}$ within this set.
By the proof of Lemma~\ref{l2} applied simultaneously
twice, given $n,f$ 
we always may
take $m_1$ resp. $m_2$ in some fixed residue classes modulo $p^f$
and within intervals $I_1:=[(1-\epsilon) ns_1,(1+\epsilon)ns_1]$
resp. $I_2:=[(1-\epsilon) ns_2,(1+\epsilon)ns_2]$, respectively, to lie within the desired regions $\mathcal{O}_{i,1}\subseteq \mathbb{R}\times \mathbb{Q}_p$ resp. $\mathcal{O}_{i,2}\subseteq \mathbb{R}\times \mathbb{Q}_p$ in step $i\ge 1$. Here again $(s_1,t_1)\in \mathbb{R}\times \mathbb{Q}_p$ resp. $(s_2,t_2)\in \mathbb{R}\times \mathbb{Q}_p$ are any points to be approximated
by $(\alpha,\beta)$ resp. $(\gamma,\rho)$.
We need to show that we may choose $m_1, m_2$ 
so that additionally $qm_1-nr-m_2\ne 0$
for any integers $|q|, |r|\le (1/2-\epsilon)n$. In other words the proof of Lemma~\ref{l40} (for $k=1$) amounts to the following lemma.

\begin{lemma}
Let $\epsilon>0$, $p$ be a prime and $f\ge 1$ be an integer. For any large enough prime $n$, and any intervals $I_1, I_2\subseteq \{0,1,\ldots,n-1\}$
of length $\ge \epsilon n$ and
integers $v_1, v_2\in \{0,1,\ldots,p^f-1\}$, we can choose 
integers $m_1, m_2$ so that
\[
m_i\in I_i, \qquad   m_i\equiv v_i \bmod p^f, \; (i=1,2)
\]
and for any integers $|q|, |r|<(1/2-\epsilon)n$ we have \eqref{eq:diekon}.
\end{lemma}

\begin{proof} 
   Let $n$ be a fixed large prime.
  By the above recalled argument,
   we may choose arbitrary $m_1, m_2$ in certain finite arithmetic sequences within $\mathbb{Z}/(n\mathbb{Z})$ with increment $p^f$ inside $I_1, I_2$ that satisfy everything apart
   from the condition involving \eqref{eq:diekon}. Denote
   these arithmetic sequences by $\mathcal{M}_1$ resp. $\mathcal{M}_2$.
   Reducing modulo $n$ yields that for any 
  pair $m_1\in \mathcal{M}_1, m_2\in \mathcal{M}_2$ not satisfying \eqref{eq:diekon}, i.e.
  with $qm_1-nr-m_2=0$, we have $q\equiv m_1^{-1}m_2\bmod n$.
  Now it suffices to show that we may take $m_1\in \mathcal{M}_1, m_2\in \mathcal{M}_2$ so that
  \begin{equation} \label{eq:aran}
  m_1^{-1}m_2\in I_3:=((1/2-\epsilon)n, (1/2+\epsilon)n).
  \end{equation}
  Then indeed for any integer $k$
  we have $|q+kn|>(1/2-\epsilon)n$, and \eqref{eq:diekon} follows. To see we can arrange \eqref{eq:aran}, note first that as $n$ is prime, $\mathcal{M}_2$ can be written as a twisted
  interval 
  \[
  \mathcal{M}_2= p^f \cdot \{ g , g+1, \ldots, g+M\}, 
  \]
  for some $g\in \mathbb{Z}/(n\mathbb{Z})$ and $M=\lfloor \epsilon n/p^f\rfloor\gg n$, so in particular $|\mathcal{M}_2|\gg n$. The set $\mathcal{M}_1$ and thus also $\mathcal{M}_1^{-1}=\{m_1^{-1}: m_1\in \mathcal{M}_1\}$ in $\mathbb{Z}/(n\mathbb{Z})$ is also 
  of size $|\mathcal{M}_1^{-1}|=|\mathcal{M}_1|\ge M\gg n$. We show that the set  
  $\mathcal{M}_1^{-1} \cdot \mathcal{M}_2=\{ m_1^{-1}m_2: m_1\in \mathcal{M}_1, m_2\in \mathcal{M}_2 \}$
  has small complement of size $o(n)$ as $n\to\infty$ in $\mathbb{Z}/(n\mathbb{Z})$. If true 
  then as $|I_3|\gg n$, for large $n$ we can choose $m_1\in \mathcal{M}_1, m_2\in \mathcal{M}_2$ for which indeed \eqref{eq:aran} holds.
  As multiplying by $p^{-f}$ induces a bijection of $\mathbb{Z}/(n\mathbb{Z})$ and thus 
  $|\mathcal{M}_2|= |p^{-f}\mathcal{M}_2|$,
  we may assume $f=0$ so that $\mathcal{M}_2$ becomes an interval. Since $n$ is prime, $\mathcal{M}_2$ is an interval and by the lower bounds $|\mathcal{M}_i|\gg n$, we can indeed directly 
  apply~\cite[Lemma~6.1]{ichulc} with $N:=n$, $\mathcal{H}:= \mathcal{M}_2$
  and $\mathcal{M}:= \mathcal{M}_1$ to see 
  that the exceptional set $(\mathcal{M}_1^{-1}\cdot \mathcal{M}_2)^c$ in $\mathbb{Z}/(n\mathbb{Z})$ indeed has cardinality $|(\mathcal{M}_1^{-1}\cdot \mathcal{M}_2)^c|\le n^{1-\eta}=o(n)$
  for some fixed $\eta>0$. This finishes the proof.
\end{proof}

The deduction of Theorem~\ref{inhot} from the lemmas
works as in~\S~\ref{se45}.




   \section{Proof of Theorem~\ref{pth}}
The assumption implies
for any $(\alpha,\boldsymbol{\beta})\in \mathbb{R}\times \prod \mathbb{Z}_{p_j}$ that
$|q\beta_j-r-\rho_j|_{p_j}= |\rho_j|_{p_j}>1$ for each $1\le j\le k$ and any rational integers $q,r$. Consequently 
    for the upper limit in \eqref{eq:limm}
    to become positive it suffices to have
    \begin{equation} \label{eq:hei}
    \limsup_{Q\to\infty} Q \cdot \inf_{q,r\in\mathbb{Z}\setminus \{0\}: |q|\le Q}
   \vert q\alpha-r-\gamma| > 0.
    \end{equation}
    This is generically true, indeed
    for any fixed $\gamma\notin \mathbb{Z}$ the sets
     \[
    \mathcal{T}_{\gamma,c}:= \{ \alpha\in\mathbb{R}:  Q \cdot \inf_{q,r\in\mathbb{Z}\setminus \{0\}: |q|\le Q}
   \vert q\alpha-r-\gamma| > c, \quad Q\ge Q_0(\alpha,\gamma) \}, \qquad c>0,
    \]
    are of full Lebesgue measure  by Kim-Kim~\cite[Theorem~1.4]{kim} and thus also
    dense $G_{\delta}$ sets as we explain below. When $\gamma\in\mathbb{Z}$, the same holds  
    for $c=1/2$, which suffices, and any irrational real $\alpha$
    by a rather easy result of Khintchine~\cite{khint}. 
    Finally from the full measure claim (density suffices in fact) 
    of the sets $\mathcal{T}_{\gamma,c}$
    the dense $G_{\delta}$ property of $\mathcal{T}_{\gamma,c}$ 
    and thus
    residuality of the set of $\alpha$ satisfying \eqref{eq:hei}
    can be deduced. Clearly full measure directly implies density. The $G_{\delta}$ property can be shown
    by a similar argument as in some proofs above: Consider for fixed $c>0$ consider the sets
    \[
    \mathcal{H}_{\gamma}(Q)= \{ \alpha\in\mathbb{R}: \min_{p,r\in\mathbb{Z}, |q|\le Q} |q\alpha-r-\gamma| \le cQ^{-1} \}
    \]
    which are easily seen to be closed. Hence the countable intersection $\mathcal{F}_{\gamma}(Q_0):=\cap_{Q\ge Q_0} \mathcal{H}_{\gamma}(Q_0)$ is closed as well
    for any integer $Q_0$, thus the countable union $\Sigma_{\gamma}:=\cup_{Q_0\ge 1} \mathcal{F}_{\gamma}(Q_0)$ is $F_{\sigma}$.
    Hence its complement $\Sigma_{\gamma}^c$ is $G_{\delta}$, which however this set is precisely $\mathcal{T}_{\gamma,c}$. 

    

  \section{Proof Theorem~\ref{iho}} \label{pfiho}

    For fixed $p$-badly approximable $\gamma$, let $c>0$ be so that $\Vert q\gamma\Vert >c$ for all integers of the form $q=p^{a}$, $a\in \mathbb{N}$. 

    Let $\epsilon\in (0,1/2)$ be arbitrary.
   Assume $\alpha\in\mathbb{R}$ has the property that
   for some integer sequences $a_k, w_k$ with $a_k\to\infty$ we have
   \begin{equation}  \label{eq:SAT}
   |p^{a_k} \alpha - w_k \vert < p^{-(1+\epsilon)a_k}.
   \end{equation}
   We show any such $\alpha$ lies in $\mathcal{B}(\gamma)$.
   Let
   \[
   Q_k= p^{a_k}-1.
   \]
   Now assume for arbitrarily large $k$ there are integers $q_k, r_k$ with $1\le |q_k|\le Q_k$
   such that
   \[
   Q_k|q_k|_p|q_k \alpha-r_k-\gamma| < (1-2\epsilon)c.
   \]
    Write $q_k=p^{b_k} d_k$ with $p\nmid d_k$ so that $|q_k|_p=p^{-b_k}$ and if $k$ is large enough
    \[
    |q_k \alpha-r_k-\gamma| < (1-\epsilon)c p^{b_k-a_k}.
    \]
    First note that $b_k<a_k$ since $0<|q_k|\le Q_k$. 
    Now triangle inequality  together with \eqref{eq:SAT} yields
    \begin{equation}  \label{eq:LHS}
    |d_k (p^{a_k} \alpha - w_k) - p^{a_k-b_k}(q_k \alpha-r_k-\gamma)| \le |d_k| p^{-(1+\epsilon)a_k} + (1-\epsilon)c.
    \end{equation}
    Since $|d_k|\le Q_k/p^{b_k}<p^{a_k-b_k}$, this yields
    for large $k$
    \[
    |d_k (p^{a_k} \alpha - w_k) - p^{a_k-b_k}(q_k \alpha-r_k-\gamma)| \le
    p^{-b_k-\epsilon a_k} +(1-\epsilon)c\le Q_k^{-\epsilon} +(1-\epsilon)c 
    < c, \quad k\ge k_0.
    \]
    On the other hand, the left hand side of
    \eqref{eq:LHS}
    can be rewritten $p^{a_k-b_k} \gamma - v_k$ for an integer $v_k=d_k w_k-p^{a_k-b_k}r_k$, hence
    \[
    |d_k (p^{a_k} \alpha - w_k) - p^{a_k-b_k}(q_k \alpha-r_k-\gamma)|= |p^{a_k-b_k} \gamma - v_k| \ge c, \qquad k\ge 1,
    \]
    by assumption on $\gamma$. Combining the estimates
    gives a contradiction.

  It is not hard to verify that
  the set of $\alpha$ satisfying \eqref{eq:SAT} as $\epsilon\to 0$ has the desired properties, 
  see the proof of~\cite[Theorem 3.1]{ichulc}. Moreover
  it is independent of $\gamma$, so
  we may intersect the sets $\mathcal{B}(\gamma)$ where $c>0$ is arbitrary.

   \subsection{Proof of Corollary~\ref{ciho}}

   First we check that the set of $p$-badly approximable numbers is a thick set in $\mathbb{R}$ (i.e. of Hausdorff dimension $1$ in every non-empty open interval).
   Indeed, if $p>2$ it contains for any integer $t\ge 2$ the
   set $\Omega_t$ of real numbers with base $p$ expansion 
   having digit $1$ at places
   $kt,\; k\in\mathbb{N}$. (If $p=2$ use the string $01$ instead.) Then $\Omega_t$ satisfies the conditions of Falconer's~\cite[Example 4.6]{falconer} with  
   parameters $P_n=p^t$ and $\varepsilon_n=p^{-(n-1)t}-p^{-nt}\asymp_t p^{-(n-1)t}$ for $n\ge 1$; it yields that
   $\Omega_t$ has Hausdorff dimension at least
   \[
   \liminf_{n\to\infty} \frac{ \log(P_1P_2\cdots P_{n-1}) }{ -\log(P_n\varepsilon_n) }\ge \liminf_{n\to\infty}\frac{(n-1)t}{(n-1)t+O(1)},
   \]
   which tends to $1$ as $n\to\infty$. Clearly we may restrict the construction to any interval.

   From this and the well-known principle $\dim_H(A\times B)\ge \dim_H(A)+\dim_H(B)$ for Hausdorff dimension of Cartesian products~\cite{mars} (also in~\cite{tricot}),
    from Theorem~\ref{iho} we directly infer the Hausdorff dimension result for $\Gamma_p$.

  For the dense $G_{\delta}$ property, note that by the proof
  of Theorem~\ref{iho} for small enough fixed $c>0$ the set 
   \[
       \Gamma_p(c):= \left\{ (\alpha,\gamma)\in\mathbb{R}^2:\;
       Q\min_{q,r\in\mathbb{Z},\;|q|\le Q}|q\alpha-r-\gamma|\cdot |q|_p >c, \quad Q\ge Q_0(\alpha,\gamma)  \right\}
       \]
  is dense. Indeed, the set of $c$-badly approximable $\gamma$ is clearly dense in $\mathbb{R}$ for any $c>0$, and by the proof 
  for small $c>0$ the limsup constant within $\Gamma_p$ can be chosen equal $c>0$ as well (Remark~\ref{reh2}) for some fixed dense $G_{\delta}$ set of $\alpha\in\mathbb{R}$, hence their Cartesian product is dense in $\mathbb{R}^2$ and is contained in $\Gamma_p(c)$. On the other hand, by the usual machinery applied frequently above, it is readily checked that for any $c>0$ the set $\Gamma_p(c)$ is a $G_{\delta}$ set. Combining this we get that $\Gamma_p(c)$ contains some dense $G_{\delta}$ set for small enough $c>0$, hence clearly the same is true for $\Gamma_p= \cup_{c>0} \Gamma_p(c)$.

  \begin{remark}
      We note that the smaller set obtained from taking 
      the Cartesian product
      of the $p$-badly approximable $\{ \gamma\}$ with the set in \eqref{eq:SAT} is not
      dense $G_{\delta}$ (or residual) in $\mathbb{R}^2$, actually it is meager since this is true for $\{ \gamma\}\subseteq \mathbb{R}$ (within complement of $p$ Liouville numbers which are dense $G_{\delta}$) and thus for $\{ \gamma\}\times \mathbb{R}$; this shows that the inclusion induced by Theorem~\ref{iho} is proper.
  \end{remark}

\section{Proof of Theorem~\ref{schach} and a remark on~\cite{badbug} }  \label{bb}

    For simplicity let us restrict to the classical two variable setting (EK+), the general version is proved similarly.
    The set of counterexamples to (EK+) being meager is an easy consequence of the fact that it is contained in $Bad_{\mathbb{R}}\times Bad_{\mathbb{Q}_p}$ the product of badly approximable real and $p$-adic numbers. In particular
    the projections onto the coordinates contain no (real resp. $p$-adic) Liouville numbers $\alpha, \beta$, which form dense $G_{\delta}$ sets. Finally the Cartesian product of meager sets
    is clearly again meager (as it lies in the complement of the Cartesian product of dense $G_{\delta}$ sets, which is again dense $G_{\delta}$ by considering products of the dense open factor sets).
    We need to show density.
    By~\cite{badbug} the counterexamples to (EK+) contain the set
    \begin{equation} \label{eq:2}
    \{(\alpha,\beta)\in \mathbb{R}\times \mathbb{Q}_p: P(\alpha)=P(\beta)=0\; \text{for some quadratic irreducible } P\in\mathbb{Z}[X]\}.
    \end{equation}
    We need to show that this set is dense. Indeed we conclude by proving:

    \begin{lemma}
        The set in \eqref{eq:2} 
        is dense in $\mathbb{R}\times \mathbb{Q}_p$.
    \end{lemma}

    Let $\gamma\in \mathbb{R}$ and $\gamma_p\in\mathbb{Q}_p$ be any quadratic irrationalities with the same integer minimal polynomial $P(X)=a_2X^2+a_1X+a_0$.
    Let us consider pairs $(\gamma+m/n,\gamma_p+m/n)$ for rational $m/n$, which again have quadratic irrational entries and the same minimal polynomial $n^2P(X)-2mna_2X-mna_1+a_2m^2\in\mathbb{Z}[X]$. If these 
    pairs are dense in $\mathbb{R}\times \mathbb{Q}_p$, then we are done. Hence by translation 
    we may reduce the problem to showing that
    $\{ (m/n,m/n): m,n\in\mathbb{Z}\}$ is dense in $\mathbb{R}\times \mathbb{Q}_p$. 
    However this is an immediate consequence of Lemma~\ref{l2}.



   \begin{remark}
       Theorem~\ref{schach} can be used to prove a weaker version of
       Theorem~\ref{45}. For $\Phi:\mathbb{N}\to(0,\infty)$ with $\Phi(t)\to\infty$ as $t\to\infty$ arbitrarily slowly it can be shown that 
    \begin{equation*} 
    \{ (\alpha,\beta)\in \mathbb{R}\times \mathbb{Q}_p: 
    \limsup_{Q\to\infty}  Q\Phi(Q)\min_{q,r\in\mathbb{Z}\setminus\{0\}, \max\{|q|,|r|\}\le Q }
   \vert q\alpha-r|\cdot |q\beta-r|_p = \infty\}
    \end{equation*}
    is a dense $G_{\delta}$ set.
    The $G_{\delta}$ property can be proved analogously
    to Theorem~\ref{45}, and the density follows a fortiori
    from Theorem~\ref{schach}. However, it seems not 
    possible to deduce the same result without $\Phi$, 
    that is showing that the set
           \begin{equation} \label{eq:sat}
    \{ (\alpha,\beta)\in \mathbb{R}\times \mathbb{Q}_p:\limsup_{Q\to\infty} Q \min_{q,r\in\mathbb{Z}\setminus\{0\}, \max\{|q|,|r|\}\le Q } 
   \vert q\alpha-r|\cdot |q\beta-r|_p\ge \delta\}
    \end{equation}
    for some $\delta>0$ is dense $G_{\delta}$, still weaker than Theorem~\ref{45}. The $G_{\delta}$ property is again easy to see, so for this
it would be sufficient to have an {\em effective} density result, with respect to the result from~\cite{badbug} we used. Indeed,
    in~\cite{badbug} it is shown that
    if $\alpha\in \mathbb{R}$ and $\beta\in\mathbb{Q}_p$
    are roots of some irreducible quadratic integer polynomial $P(X)=a_2X^2+a_1 X+a_0$ with conjugates
    $\alpha^{\prime}$ and $\beta^{\prime}$, then
    \[
    \inf_{r,q\in\mathbb{Z}: qr\ne 0} \max\{ |q|,|r|\} \vert q\alpha-r|\cdot |q\beta-r|_p \ge 
    \frac{1}{|a_2||a_2|_p\cdot (1+|\alpha^{\prime}|)\max\{ 1,|\beta^{\prime}|_p\} }.
    \]
    (Remark: This naturally generalizes and yields Theorem~\ref{easyth}.)
    Clearly the same estimate holds for our limsup in the uniform problem. Thus, if for some {\em fixed} $\delta>0$ 
    we find a dense set of $(\alpha,\beta)\in\mathbb{R}\times \mathbb{Q}_p$ for which we find a sequence of integer polynomials $P_n(X)$ with right hand side uniformly bounded below by $\delta$ and roots $\alpha_n\to \alpha$ and $\beta_n\to \beta$, then the claim (set in \eqref{eq:sat} being dense $G_{\delta}$) follows. 

    However, this condition cannot be satisfied.
    Indeed, we would require for $P_n(X)=a_{2,n}X^2+a_{1,n}X+a_{0,n}$ with roots
    $\alpha_n,\alpha_n^{\prime}$ in $\mathbb{R}$ and $\beta_n,\beta_n^{\prime}$ in $\mathbb{Q}_p$
    that
\[
|a_{2,n}|\cdot |a_{2,n}|_p\ll 1, \quad |\alpha_n-\alpha|\to 0, \quad |\beta_n-\beta|_p\to 0,\quad |\alpha_n^{\prime}|\ll 1,\quad |\beta_n^{\prime}|_p\ll 1.
\]
In particular given $\alpha,\beta$ this forces a uniform bound
\begin{equation} \label{eq:5}
    \max\{ |a_{2,n}|\cdot |a_{2,n}|_p, |\alpha_n|,  |\beta_n|_p, |\alpha_n^{\prime}|, |\beta_n^{\prime}|_p\}\ll 1.
\end{equation}
The first condition implies $a_{2,n}=p^{b_n}M_{n}$ with
$|M_n|\ll 1$ uniformly. Now we distinguish two case: Case 1: $b_n\to\infty$ on some subsequence, which we may identify with the full sequence. Thus, 
since we can assume coprimality of coefficients of $P_n$,
either $p\nmid a_{1,n}$ or $p\nmid a_{0,n}$.
We further get either $|a_{1,n}/a_{2,n}|_p=1/|a_{2,n}|_p=p^{b_n}\to\infty$ or 
similarly $|a_{0,n}/a_{2,n}|_p\to\infty$. However by $\beta_n+\beta_n^{\prime}=a_{1,n}/a_{2,n}$ and $\beta_n\beta_n^{\prime}=a_{0,n}/a_{2,n}$, taking $p$-norms this contradicts \eqref{eq:5}. Case 2: $b_n\ll 1$ uniformly. Then $|a_{2,n}|\ll 1$ uniformly as well. But then, if the set of pairwise distinct polynomials $P_n$ is infinite, either
$|a_{1,n}/a_{2,n}|\to\infty$ or 
$|a_{0,n}/a_{2,n}|\to\infty$ (on a subsequence which we can identify with the full sequence). But again by 
$\alpha_n+\alpha_n^{\prime}=a_{1,n}/a_{2,n}$ and $\alpha_n\alpha_n^{\prime}=a_{0,n}/a_{2,n}$ this contradicts \eqref{eq:5}. Finally if only finitely many pairwise distinct $P_n$ appear, then the set of obtained limit pairs $(\alpha,\beta)\in\mathbb{R}\times \mathbb{Q}_p$ are just among the roots of these polynomials thus finite and not dense, contradiction again. 
   \end{remark}

\end{document}